\documentclass[12pt,reqno]{amsart} 

\usepackage{mathrsfs,amsfonts,amsthm,amsmath,amssymb,thmtools} 
\usepackage[dvipsnames]{xcolor} 

\usepackage{enumitem}                
\usepackage{lineno}                 

\usepackage[numbers,sort&compress]{natbib}  

\usepackage{graphics}
\usepackage{graphicx}   
\graphicspath{{images/}} 
\usepackage{subfig}     
\usepackage{rotating}

\usepackage[hyperindex, pdfencoding = auto, psdextra, bookmarksdepth = 4]{hyperref}  
\hypersetup{
    bookmarksopen      = true,
    bookmarksopenlevel = 1,
    bookmarksnumbered  = true,
    pdftitle    = {},
    pdfauthor   = {},
    linktoc     = page,
    anchorcolor = green,
    colorlinks  = true,        
    linkcolor   = black,
    citecolor   = blue,
    filecolor   = blue,
    urlcolor    = magenta,
}

\usepackage[capitalise, noabbrev, nameinlink]{cleveref}    

\theoremstyle{plain}

\newtheorem{theorem}{Theorem}[section]
\newtheorem{lemma}[theorem]{Lemma}

\newtheorem{proposition}[theorem]{Proposition}
\newtheorem{corollary}[theorem]{Corollary}

\theoremstyle{definition}   

\makeatletter
    \def\subsection{\@startsection{subsection}{2}%
    \z@{.5\linespacing\@plus.7\linespacing}{.3\linespacing}%
    {\normalfont\bfseries}}
\makeatother 

\makeatletter                                         
    \newcommand{\LeftEqNo}{\let\veqno\@@leqno}        
\makeatother

\numberwithin{equation}{section}                      

\begin{document}

\

\vspace{-2cm}

\title[The bicommutant property in ultraproduct factors]
{The bicommutant property in ultraproduct factors}

\author{Minghui Ma}
\address{Minghui Ma, School of Mathematical Sciences, Dalian University of Technology, Dalian, 116024, China}
\email{minghuima@dlut.edu.cn}

\author{Liguang Wang}
\address{Liguang Wang, School of Mathematical Sciences, Qufu Normal University, Qufu, Shandong, 273165, China}
\email{wangliguang0510@163.com}

\author{Zhenquan Wang}
\address{Zhenquan Wang, School of Mathematical Sciences, Qufu Normal University, Qufu, Shandong, 273165, China}
\email{wangzhenquan1997@163.com}


\makeatletter
\@namedef{subjclassname@2020}{\textup{2020} Mathematics Subject Classification}
\makeatother

\begin{abstract}
We construct an outer action $\alpha$ of the free group $\mathbb F_2$ on the hyperfinite type $\mathrm{II}_1$ factor $\mathcal R$ such that the crossed product $\mathcal M=\mathcal R\rtimes_\alpha\mathbb F_2$ is a nonhyperfinite type $\mathrm{II}_1$ factor satisfying $(\mathcal M'\cap\mathcal M^\omega)'\cap\mathcal M^\omega=\mathcal M$ for every free ultrafilter $\omega$ on $\mathbb N$.
This gives a negative answer to Popa's ultrapower bicommutant problem.
We further prove that every countably saturated type $\mathrm{II}_1$ factor $\mathcal P$ contains a subfactor $\mathcal N$ isomorphic to $\mathcal L(\mathbb F_2)$ such that $(\mathcal N'\cap\mathcal P)'\cap\mathcal P =\mathcal N$.
This disproves Popa's bicommutant conjecture for every ultraproduct type $\mathrm{II}_1$ factor.
\end{abstract}

\maketitle

\section{Introduction}

In their pioneering work on rings of operators, Murray and von Neumann \cite{MvN-36} introduced the notion of normalcy for factors.
A factor $\mathcal P$ is said to be \emph{normal} if
\begin{equation*}
    (\mathcal A'\cap\mathcal P)'\cap\mathcal P=\mathcal A
\end{equation*}
for every von Neumann subalgebra $\mathcal A\subseteq\mathcal P$.
They showed that every type $\mathrm{I}$ factor is normal \cite[Lemma~11.2.2]{MvN-36} and asked which factors are normal \cite[Problem~10]{MvN-36}.
Fuglede and Kadison \cite[Theorem~3]{FK-51} proved that no type $\mathrm{II}$ factor is normal, and Connes \cite[Theorem~1.6.1]{Connes-73} subsequently established the same conclusion for type $\mathrm{III}$ factors with separable predual.
Following Kadison \cite{Kadison-62}, we say that $\mathcal A$ is \emph{normal} in $\mathcal P$ if the above relative bicommutant identity holds for $\mathcal A$.

Let $\mathcal R^\omega$ be the ultrapower of the separable hyperfinite type $\mathrm{II}_1$ factor $\mathcal R$ along a free ultrafilter $\omega$ on $\mathbb N$.
A remarkable property of $\mathcal R$ is that every von Neumann subalgebra of $\mathcal R$ is normal in $\mathcal R^\omega$.
In particular, $(\mathcal R'\cap\mathcal R^\omega)'\cap\mathcal R^\omega=\mathcal R$.
This ultrapower bicommutation property has its origins in an observation of Connes \cite[pp.~73--74]{Connes-76} in his celebrated paper on the classification of injective factors.

Popa \cite[Theorem~2.1]{Popa-14} proved a general ultraproduct bicommutant theorem, which states that every amenable von Neumann subalgebra $\mathcal A\subseteq\mathcal P$ with separable predual is normal in $\mathcal P$ whenever $\mathcal P$ is an ultraproduct type $\mathrm{II}_1$ factor.
He further conjectured that this bicommutation property characterizes amenability among von Neumann subalgebras with separable predual \cite[Conjecture~2.3.1]{Popa-14}.
In particular, Popa asked whether a type $\mathrm{II}_1$ factor $\mathcal M$ with separable predual satisfying
\begin{equation*}
	(\mathcal M'\cap\mathcal M^\omega)'\cap\mathcal M^\omega
	=\mathcal M
\end{equation*}
must be isomorphic to $\mathcal R$.
He observed that any such factor must be McDuff and cannot be a tensor product of a non-Gamma type $\mathrm{II}_1$ factor with $\mathcal R$ \cite[p.~5830]{Popa-14}.
According to Popa \cite{Popa-21}, this question, known as the ultrapower bicommutant problem, was apparently raised by Connes and Takesaki in informal discussions in the 1970s.
It also appears in Kunnawalkam Elayavalli's list \cite[Problem~41]{KE-26}.
In this paper, we give a negative answer by constructing an outer action of $\mathbb F_2$ on $\mathcal R$ whose crossed product is nonhyperfinite and satisfies this bicommutation identity.

Let $\mathbb F_2=\langle a,b\rangle$ denote the free group on two generators $\{a,b\}$.
We identify the symmetric group $S_d$ with the subgroup of permutation matrices in $\mathcal U(M_d(\mathbb C))$ for every $d\geqslant 2$.
Choose homomorphisms $\pi_n\colon\mathbb F_2\to S_{d_n}$ such that every homomorphism $\pi\colon\mathbb F_2\to S_d$ for $d\geqslant 2$ occurs infinitely often.
Define
\begin{equation}\label{equ crossed-product}
	\mathcal R=\overline\bigotimes_{n=1}^\infty M_{d_n}(\mathbb C),
	\qquad
	\alpha_g=\bigotimes_{n=1}^\infty\operatorname{Ad}(\pi_n(g)),
	\qquad
	\mathcal M=\mathcal R\rtimes_\alpha\mathbb F_2.
\end{equation}
Here the infinite tensor product is taken with respect to the normalized traces, and the action $\alpha$ preserves the resulting trace on $\mathcal R$.
The following is our first main result.

\begin{theorem}\label{thm main-1}
The action $\alpha$ is outer and the crossed product $\mathcal M=\mathcal R\rtimes_\alpha\mathbb F_2$ is a nonhyperfinite type $\mathrm{II}_1$ factor satisfying $(\mathcal M'\cap\mathcal M^\omega)'\cap\mathcal M^\omega=\mathcal M$ for every free ultrafilter $\omega$ on $\mathbb N$.
\end{theorem}

We now return to Popa's original conjecture \cite[Conjecture~2.3.1]{Popa-14}.
He conjectured that if $\mathcal P$ is an ultraproduct type $\mathrm{II}_1$ factor, then every normal von Neumann subalgebra of $\mathcal P$ with separable predual is amenable.
He explicitly singled out the cases $\mathcal P=\mathcal R^\omega$ and $\mathcal P=\prod_\omega M_n(\mathbb C)$.
By replacing the diagonalization argument in the proof of \cite[Theorem~2.1]{Popa-14} with countable saturation, one sees that Popa's bicommutant theorem remains valid for countably saturated type $\mathrm{II}_1$ factors.
Our second main result shows that the converse fails in every such factor.

\begin{theorem}\label{thm main-2}
Let $\mathcal P$ be a countably saturated type $\mathrm{II}_1$ factor.
Then there exists a subfactor $\mathcal N\subseteq\mathcal P$ isomorphic to $\mathcal L(\mathbb F_2)$ such that $(\mathcal N'\cap\mathcal P)'\cap\mathcal P=\mathcal N$.
\end{theorem}

Tracial ultraproducts of finite factors with respect to free ultrafilters on $\mathbb N$ are countably saturated \cite[Proposition~4.11]{FHS-14}.
Consequently, \Cref{thm main-2} disproves Popa's conjecture for every ultraproduct type $\mathrm{II}_1$ factor.
We also establish a commuting square property for separable normal subfactors of countably saturated type $\mathrm{II}_1$ factors in \Cref{prop commuting-square-saturated} and derive an exact distance formula involving commutators in \Cref{cor separation-saturated}.

The proofs of both main results rely on the finite-dimensional construction in \Cref{cor correlation}.
In \Cref{sec proof-1}, we combine this construction with a tensor flip and a compactness argument to prove \Cref{thm main-1}.
In \Cref{sec proof-2}, we use an averaging argument to obtain commutator estimates in arbitrary type $\mathrm{II}_1$ factors and then apply countable saturation to prove \Cref{thm main-2}.

\section{Proof of \Cref{thm main-1}}
\label{sec proof-1}

We denote the symmetric difference of two sets $A$ and $B$ by $A\triangle B$.
Write $|g|$ for the reduced word length of $g\in\mathbb F_2$.
For every integer $n\geqslant0$, let
\begin{equation*}
    B_n=\{g\in\mathbb F_2\colon |g|\leqslant n\}.
\end{equation*}
The following lemma realizes word length on a prescribed ball of $\mathbb F_2$ by counting edges in a finite Cayley graph.
For completeness, we include a direct proof based on the edge parity argument of Arzhantseva, Guentner, and \v Spakula \cite[Proposition~3.11]{AGS-12}.

\begin{lemma}\label{lem finite-quotient}
For every integer $N\geqslant 1$, there exist a finite group $G$, a surjective homomorphism $\varphi\colon\mathbb F_2\to G$, a finite set $\mathcal E$, and subsets $A_t\subseteq\mathcal E$ for $t\in G$ satisfying the following conditions:
\begin{enumerate}
\item[$(1)$] The restriction of $\varphi$ to $B_N$ is injective;
\item[$(2)$] $|A_{st}\triangle A_s|=|A_t|$ for all $s,t\in G$;
\item[$(3)$] $\{t\in G\colon |A_t|\leqslant k\}=\varphi(B_k)$ for every integer $0\leqslant k\leqslant N$.
\end{enumerate}
\end{lemma}

\begin{proof}
For $r=a,b$, let $D_r=B_N\cap r^{-1}B_N$.
Then there exists a permutation $\sigma_r$ of $B_N$ such that $\sigma_r(g)=rg$ for every $g\in D_r$.
Let $H=\langle\sigma_a,\sigma_b\rangle$ and let $\sigma\colon\mathbb F_2\to H$, $g\mapsto\sigma_g$, be the homomorphism determined by $\sigma_a$ and $\sigma_b$.
It follows from the construction of $\sigma_a$ and $\sigma_b$ that $\sigma_g(1)=g$ for every $g\in B_N$.
Thus, $\sigma$ is injective on $B_N$.
Since every element of $B_{2N}$ can be written as $g^{-1}h$ for some $g,h\in B_N$, we have
\begin{equation*}
    \ker\sigma\cap B_{2N}=\{1\}.
\end{equation*}
We consider the right Cayley graph of $H$ with unoriented edge set
\begin{equation*}
    \mathcal E=\bigl\{\{\sigma_g,\sigma_{gr}\}\colon g\in\mathbb F_2,\ r\in\{a,b\}\bigr\}.
\end{equation*}
Since $\ker\sigma\cap B_{2N}=\{1\}$, every simple cycle has length greater than $2N$.
Moreover, left multiplication by every element of $H$ induces a permutation of $\mathcal E$.

For every $g\in\mathbb F_2$, let $C_g$ be the set of edges traversed an odd number of times by the walk from $\sigma_1$ to $\sigma_g$ determined by a word representing $g$, regardless of direction.
Since cancelling two adjacent inverse letters removes two traversals of the same edge, $C_g$ is well defined.
For all $g,h\in\mathbb F_2$, counting edge traversals modulo two in the concatenation of the walk corresponding to $g$ and the left translate by $\sigma_g$ of the walk corresponding to $h$ gives
\begin{equation*}
    C_{gh}=C_g\triangle\sigma_g C_h.
\end{equation*}
Identify the subsets of $\mathcal E$ with their characteristic functions in $(\mathbb Z/2\mathbb Z)^{\mathcal E}$.
Since the multiplication in the semidirect product $(\mathbb Z/2\mathbb Z)^{\mathcal E}\rtimes H$ is given by
\begin{equation*}
    (A,s)(B,t)=(A\triangle sB,st),
\end{equation*}
we may define a homomorphism by
\begin{equation*}
    \varphi\colon\mathbb F_2\to
    (\mathbb Z/2\mathbb Z)^{\mathcal E}\rtimes H,
    \qquad g\mapsto(C_g,\sigma_g).
\end{equation*}
Let $G=\varphi(\mathbb F_2)$.
Since $\sigma$ is injective on $B_N$, so is $\varphi$.
This proves (1).

Write $t=(A_t,p_t)$ for every $t\in G$.
Since $A_{st}=A_s\triangle p_sA_t$ for all $s,t\in G$, we have
\begin{equation*}
    |A_{st}\triangle A_s|=|p_sA_t|=|A_t|.
\end{equation*}
This proves (2).

It remains to prove (3).
Fix an integer $0\leqslant k\leqslant N$.
Since $|C_g|\leqslant |g|$ for every $g\in\mathbb F_2$, we have
\begin{equation*}
    \varphi(B_k)\subseteq\{t\in G\colon |A_t|\leqslant k\}.
\end{equation*}
Conversely, suppose that $g\in\mathbb F_2$ and $|C_g|\leqslant k$.
Since every simple cycle has length greater than $2N$, the edges in $C_g$ form a forest.
In the walk corresponding to $g$, each intermediate arrival is paired with a departure.
Since deleting pairs of traversals of the same edge preserves the parity of the degree of every vertex, the only vertices of odd degree in $C_g$ are $\sigma_1$ and $\sigma_g$ if $\sigma_1\ne\sigma_g$, and there are none otherwise.

Recall that every finite tree with at least one edge has at least two leaves, and a finite tree with exactly two leaves is a simple path.
Since every leaf has odd degree, $C_g$ is either empty or consists of a single simple path from $\sigma_1$ to $\sigma_g$.
Reading the labels along this path gives an element
$h\in\mathbb F_2$ such that
\begin{equation*}
    |h|=|C_g|\leqslant k,\qquad
    C_h=C_g,\qquad \sigma_h=\sigma_g,
\end{equation*}
where we take $h=1$ if $C_g$ is empty.
Consequently, $\varphi(g)=\varphi(h)\in\varphi(B_k)$.
This proves (3) and completes the proof.
\end{proof}

We next realize the function $h\mapsto\rho^{|A_h|}$ as the trace of a product of two commuting symmetries.

\begin{lemma}\label{lem correlation}
Let $G$, $\varphi$, $\mathcal E$, and $A_t$ be as in \Cref{lem finite-quotient}.
For every rational number $0<\rho<1$, there exist an integer $m\geqslant2$ and commuting symmetries $s_t\in M_m(\mathbb C)$, $t\in G$, with trace zero such that
\begin{equation*}
    \operatorname{tr}_m(s_ts_{th})=\rho^{|A_h|}
    \qquad(t,h\in G).
\end{equation*}
\end{lemma}

\begin{proof}
Since $\rho$ is rational, there exist an integer $q\geqslant2$
and a diagonal symmetry $v\in M_q(\mathbb C)$ such that
$\operatorname{tr}_q(v)=\rho$.
Write
\begin{equation*}
    M_m(\mathbb C)=M_2(\mathbb C)\otimes
    \bigotimes_{e\in\mathcal E}M_q(\mathbb C),
    \qquad
    m=2q^{|\mathcal E|}.
\end{equation*}
For every $e\in\mathcal E$, let $v_e$ be the copy of $v$ in the tensor factor indexed by $e$.
Let $v_0$ be a symmetry with trace zero in the first tensor factor.
Let
\begin{equation*}
    s_t=v_0\prod_{e\in A_t}v_e,\qquad t\in G.
\end{equation*}
Clearly, the $s_t$ are commuting symmetries with trace zero.
Since $v_0^2=v_e^2=1$ for every $e\in\mathcal E$, we have
\begin{equation*}
    s_ts_{th}=\prod_{e\in A_t\triangle A_{th}}v_e
    \qquad(t,h\in G).
\end{equation*}
By the product trace and \Cref{lem finite-quotient}~(2), we have
\begin{equation*}
    \operatorname{tr}_m(s_ts_{th})
    =\rho^{|A_t\triangle A_{th}|}
    =\rho^{|A_h|}.
\end{equation*}
This completes the proof.
\end{proof}

Combining the preceding two lemmas with the right regular representation of $G$, we obtain the following finite-dimensional trace estimates.

\begin{corollary}\label{cor correlation}
For every integer $N\geqslant1$ and every finite subset $\Lambda\subseteq\mathbb Q\cap(0,1)$, there exists a homomorphism $\pi\colon\mathbb F_2\to S_d$ with $d\geqslant 2$ such that
\begin{enumerate}
\item[$(1)$] $\operatorname{tr}_d(\pi(g))=0$ whenever $1\leqslant|g|\leqslant 2N$;
\item[$(2)$] For every $\rho\in\Lambda$, there exists a symmetry $s_\rho\in M_d(\mathbb C)$ with trace zero such that
\begin{equation*}
    \operatorname{tr}_d\bigl(s_\rho\pi(g)s_\rho\pi(g)^*\bigr)
    =\rho^{|g|}
    \qquad(|g|\leqslant N)
\end{equation*}
and
\begin{equation*}
    0\leqslant\operatorname{tr}_d(x^*s_\rho xs_\rho)
    \leqslant(1-\rho^n)\sum_{|g|\leqslant n}
    |\operatorname{tr}_d(\pi(g)^*x)|^2
    +\rho^n\|x\|_2^2
\end{equation*}
for every integer $1\leqslant n\leqslant N$ and every $x\in W^*(\pi(\mathbb F_2))$.
\end{enumerate}
\end{corollary}

\begin{proof}
Let $G$, $\varphi$, $\mathcal E$, and $A_t$ be as in \Cref{lem finite-quotient}.
For every $\rho\in\Lambda$, applying \Cref{lem correlation} yields an integer $m_\rho\geqslant2$ and commuting symmetries $s_t^{(\rho)}\in M_{m_\rho}(\mathbb C)$, $t\in G$, with trace zero such that
\begin{equation*}
    \operatorname{tr}_{m_\rho}
    (s_t^{(\rho)}s_{th}^{(\rho)})
    =\rho^{|A_h|}
    \qquad(t,h\in G).
\end{equation*}
Since $\Lambda$ is finite, by taking suitable amplifications, we may assume that $m_\rho=m$ for every $\rho\in\Lambda$.
Write
\begin{equation*}
    M_d(\mathbb C)=\mathcal B(\ell^2(G))\otimes M_m(\mathbb C),
    \qquad d=m|G|.
\end{equation*}
Let $\lambda$ be the right regular representation of $G$ on $\ell^2(G)$ given by
\begin{equation*}
    \lambda_h\delta_t=\delta_{th^{-1}}
    \qquad(t,h\in G).
\end{equation*}
Let $u_h=\lambda_h\otimes I_m$ for $h\in G$ and define a homomorphism $\pi\colon\mathbb F_2\to S_d$ by
\begin{equation*}
    \pi(g)=u_{\varphi(g)}
    \qquad(g\in\mathbb F_2).
\end{equation*}
Since $\varphi$ is injective on $B_N$ and $B_{2N}=B_N^{-1}B_N$, we have $\ker\varphi\cap B_{2N}=\{1\}$.
Thus, $\operatorname{tr}_d(\pi(g))=0$ whenever $1\leqslant |g|\leqslant 2N$.
This proves (1).

Fix $\rho\in\Lambda$.
Let $\{e_{t,h}\colon t,h\in G\}$ be the canonical matrix units of $\mathcal B(\ell^2(G))$ and let
\begin{equation*}
    s_\rho=\sum_{t\in G}e_{t,t}\otimes s_t^{(\rho)}.
\end{equation*}
Clearly, $s_\rho$ is a symmetry in $M_d(\mathbb C)$ with trace zero.
Since
\begin{equation*}
    s_\rho u_hs_\rho
    =\sum_{t\in G}e_{t,th}\otimes
    s_t^{(\rho)}s_{th}^{(\rho)}
    \qquad(h\in G),
\end{equation*}
we have
\begin{equation*}
    \operatorname{tr}_d(u_{h_1}^*s_\rho u_hs_\rho)
    =\delta_{h_1,h}\rho^{|A_h|}
    \qquad(h_1,h\in G).
\end{equation*}
By \Cref{lem finite-quotient}~(1) and (3), we have $|A_{\varphi(g)}|=|g|$ for $|g|\leqslant N$.
It follows that
\begin{equation*}
    \operatorname{tr}_d\bigl(s_\rho\pi(g)s_\rho\pi(g)^*\bigr)
    =\rho^{|A_{\varphi(g)}|}
    =\rho^{|g|}
    \qquad(|g|\leqslant N).
\end{equation*}
Since $\varphi$ is surjective, the set $\{u_h\colon h\in G\}$ is an orthonormal basis of $W^*(\pi(\mathbb F_2))$ with respect to the normalized trace.
Let $x=\sum_{h\in G}c_hu_h\in W^*(\pi(\mathbb F_2))$.
Then
\begin{equation*}
    \operatorname{tr}_d(x^*s_\rho xs_\rho)
    =\sum_{h\in G}\rho^{|A_h|}|c_h|^2
    \geqslant0.
\end{equation*}
For every $1\leqslant n\leqslant N$, \Cref{lem finite-quotient}~(3) implies that $|A_h|>n$ whenever $h\notin\varphi(B_n)$.
It follows that
\begin{align*}
    \operatorname{tr}_d(x^*s_\rho xs_\rho)
    &\leqslant\sum_{h\in\varphi(B_n)}|c_h|^2
    +\rho^n\sum_{h\notin\varphi(B_n)}|c_h|^2\\
    &=(1-\rho^n)\sum_{|g|\leqslant n}
    |\operatorname{tr}_d(\pi(g)^*x)|^2
    +\rho^n\|x\|_2^2,
\end{align*}
where the last equality follows from the injectivity of $\varphi$ on $B_n$.
This proves (2).
\end{proof}

The trace identity in \Cref{cor correlation}~(2) will be used below, whereas the trace estimate will be used in the proof of \Cref{thm main-2}.

Let $\tau$ be the canonical trace on the crossed product $\mathcal M=\mathcal R\rtimes_\alpha\mathbb F_2$ and let $\|\cdot\|_2$ denote the corresponding $2$-norm.
Similarly, let $\tau_\omega$ denote the canonical trace on the ultrapower $\mathcal M^\omega$ for every free ultrafilter $\omega$ on $\mathbb N$.
With the notation in \eqref{equ crossed-product}, write $\mathcal R_k=\bigotimes_{n=1}^k M_{d_n}(\mathbb C)$ and let $u_g$ be the group unitary operator for $g\in\mathbb F_2$.
We denote by $E_{\mathcal R_k}$ the trace-preserving conditional expectation from $\mathcal R$ onto $\mathcal R_k$.

We next combine \Cref{cor correlation} with a tensor flip to construct a symmetry in $\mathcal R_k'\cap\mathcal R$ satisfying certain trace identities.

\begin{lemma}\label{lem flip}
Let $1\leqslant k\leqslant m$ and $N\geqslant1$ be integers.
Then for every rational number $0<\rho<1$, there exists a symmetry $s\in\mathcal R_k'\cap\mathcal R$ with trace zero such that
\begin{equation*}
    \|[s,u_a]\|_2^2=\|[s,u_b]\|_2^2=2(1-\rho)
\end{equation*}
and
\begin{equation*}
    \tau(x^*sxs)
    =\sum_{|g|\leqslant N}\rho^{|g|}
    \|E_{\mathcal R_k}(x_g)\|_2^2
\end{equation*}
for every $x=\sum_{|g|\leqslant N}x_gu_g$ with $x_g\in\mathcal R_m$.
\end{lemma}

\begin{proof}
Enlarging $m$ if necessary, we may assume that $k<m$.
Write $\mathcal R_m=\mathcal R_k\otimes\mathcal D$, where $\mathcal D=M_d(\mathbb C)$ and $d=\prod_{j=k+1}^m d_j$.
The restriction of $\alpha$ to $\mathcal D$ is implemented by the permutation representation
\begin{equation*}
	U_g=\bigotimes_{j=k+1}^m\pi_j(g)
	\qquad(g\in\mathbb F_2).
\end{equation*}
Since every finite permutation representation occurs infinitely often in the sequence $\{\pi_n\}_{n=1}^\infty$, there exists $n>m$ such that
\begin{equation*}
	d_n=d,
	\qquad
	\pi_n(g)=U_g
	\qquad(g\in\mathbb F_2).
\end{equation*}
Let $\widetilde{\mathcal D}$ be the $n$-th tensor factor of $\mathcal R$ and let $w$ be the flip between $\mathcal D$ and $\widetilde{\mathcal D}$.
The action on $\mathcal D\otimes\widetilde{\mathcal D}$ is implemented by $U_g\otimes U_g$, which commutes with $w$.

Applying \Cref{cor correlation} with $\Lambda=\{\rho\}$ and using the choice of the representations $\pi_n$, we obtain a symmetry $v$ on a further tensor factor such that
\begin{equation*}
	\tau(v)=0,
	\qquad
	\tau(v\alpha_g(v))=\rho^{|g|}
	\qquad(|g|\leqslant N).
\end{equation*}
Let $s=wv=vw$.
Then $s$ is a symmetry in $\mathcal R_k'\cap\mathcal R$ with trace zero.
Since $\alpha_r(w)=w$, we have
\begin{equation*}
	\|[s,u_r]\|_2^2
	=\|s-\alpha_r(s)\|_2^2
	=\|v-\alpha_r(v)\|_2^2
	=2(1-\rho)
	\qquad(r=a,b).
\end{equation*}
Let $x=\sum_{|g|\leqslant N}x_gu_g$ with $x_g\in\mathcal R_m$.
We consider the tensor product $\mathcal R_k\otimes\mathcal D\otimes\widetilde{\mathcal D}$.
By the definition of $w$, we have
\begin{equation*}
	w(a\otimes b\otimes1)w=a\otimes1\otimes b
	\qquad
	(a\in\mathcal R_k,~b\in\mathcal D).
\end{equation*}
It follows that $E_{\mathcal R_m}(wx_gw)=E_{\mathcal R_k}(x_g)$.
Since $x_g\in\mathcal R_m$, we have
\begin{equation*}
	\tau(x_g^*wx_gw)
	=\tau\bigl(x_g^*E_{\mathcal R_k}(x_g)\bigr)
	=\|E_{\mathcal R_k}(x_g)\|_2^2.
\end{equation*}
Combining this with $s(x_gu_g)s=(wx_gw)v\alpha_g(v)u_g$, we obtain
\begin{equation*}
	\tau(x^*sxs)
	=\sum_{|g|\leqslant N}\tau(x_g^*wx_gw)\tau(v\alpha_g(v))
	=\sum_{|g|\leqslant N}\rho^{|g|}\|E_{\mathcal R_k}(x_g)\|_2^2.
\end{equation*}
This completes the proof.
\end{proof}

Identify $\mathcal M$ with its diagonal copy in $\mathcal M^\omega$ and denote by $E_{\mathcal M}\colon\mathcal M^\omega\to\mathcal M$ the trace-preserving conditional expectation.
Using \Cref{lem flip}, we show that every operator orthogonal to $\mathcal M$ is orthogonal to its conjugate by a suitable symmetry in the central sequence algebra.

\begin{lemma}\label{lem separation-ultrapower}
Fix a free ultrafilter $\omega$ on $\mathbb N$.
Then for every $x\in\mathcal M^\omega$ with $E_{\mathcal M}(x)=0$, there exists a symmetry $s\in\mathcal M'\cap\mathcal R^\omega$ with trace zero such that
\begin{equation*}
    \tau_\omega(x^*sxs)=0.
\end{equation*}
\end{lemma}

\begin{proof}
For every integer $j\geqslant2$, let $\rho_j=1-1/j$ and define a positive contraction $T_j$ on $L^2(\mathcal M)$ by
\begin{equation*}
    T_j\left(\sum_{g\in\mathbb F_2}x_gu_g\right)
    =\sum_{g\in\mathbb F_2}\rho_j^{|g|}
    E_{\mathcal R_j}(x_g)u_g.
\end{equation*}
Since $\mathcal R_j$ is finite dimensional and $\rho_j^{|g|}\to0$ as $|g|\to\infty$, each $T_j$ is compact.
Write $x=(x_n)_\omega$, where $x_n\in\mathcal M$ and $\|x_n\|\leqslant\|x\|$.
Since
\begin{equation*}
    \lim_{n\to\omega}\tau(y^*x_n)
    =\tau_\omega(y^*x)
    =\tau(y^*E_{\mathcal M}(x))=0
    \qquad(y\in\mathcal M),
\end{equation*}
it follows that $x_n$ converges weakly to zero in $L^2(\mathcal M)$ along $\omega$.
Thus, the compactness of $T_j$ implies that $\|T_jx_n\|_2\to_\omega0$ for every $j\geqslant2$.
By a diagonal argument, we can choose integers $j_n\geqslant2$ such that
\begin{equation*}
    j_n\to_\omega\infty,
    \qquad
    \|T_{j_n}x_n\|_2\to_\omega0.
\end{equation*}
For every $n\geqslant1$, choose a finite Fourier sum $y_n=\sum_{|g|\leqslant N_n}y_{n,g}u_g$ with coefficients in $\mathcal R_{m_n}$, where $m_n\geqslant j_n$, such that
\begin{equation*}
    \|y_n-x_n\|_2\leqslant2^{-n}.
\end{equation*}
Applying \Cref{lem flip} with $k=j_n$, $m=m_n$, $N=N_n$, and $\rho=\rho_{j_n}$, we obtain a symmetry $s_n\in\mathcal R_{j_n}'\cap\mathcal R$ with trace zero such that
\begin{equation*}
    \|[s_n,u_a]\|_2^2=\|[s_n,u_b]\|_2^2=\frac{2}{j_n}
\end{equation*}
and
\begin{equation*}
    \tau(y_n^*s_ny_ns_n)
    =\langle T_{j_n}y_n,y_n\rangle.
\end{equation*}
Since $j_n\to_\omega\infty$, it follows that $s=(s_n)_\omega$ is a symmetry with trace zero in $\mathcal M'\cap\mathcal R^\omega$.
Moreover, since each $T_j$ is a contraction, we have
\begin{equation*}
    \|T_{j_n}y_n\|_2
    \leqslant\|T_{j_n}x_n\|_2+2^{-n}
    \to_\omega0.
\end{equation*}
It follows that
\begin{equation*}
    \tau_\omega(x^*sxs)
    =\lim_{n\to\omega}\tau(y_n^*s_ny_ns_n)
    =\lim_{n\to\omega}\langle T_{j_n}y_n,y_n\rangle
    =0.
\end{equation*}
This completes the proof.
\end{proof}

We are now ready to prove our first theorem.

\begin{proof}[Proof of \Cref{thm main-1}]
Fix $g\ne1$.
For each $k\geqslant1$, apply \Cref{lem flip} with $m=k$, $N=|g|$, and $\rho=1/2$ to obtain a symmetry $s_k\in\mathcal R_k'\cap\mathcal R$.
Then
\begin{equation*}
	\|\alpha_g(s_k)-s_k\|_2^2
	=2-2\tau(u_g^*s_ku_gs_k)
	=2(1-2^{-|g|})>0.
\end{equation*}
Since $\{s_k\}_{k=1}^\infty$ is a central sequence in $\mathcal R$, $\alpha_g$ cannot be inner.
Hence $\alpha$ is outer.
It follows from \cite[Proposition~13.1.5(ii)]{KR-97} that $\mathcal M$ is a type $\mathrm{II}_1$ factor.
Since $\mathcal M$ contains a copy of the free group factor $\mathcal L(\mathbb F_2)$, it is nonhyperfinite.

Fix a free ultrafilter $\omega$ on $\mathbb N$.
Let $x\in(\mathcal M'\cap\mathcal R^\omega)'\cap\mathcal M^\omega$ and $\mathring{x}=x-E_{\mathcal M}(x)$.
By \Cref{lem separation-ultrapower}, there exists a symmetry $s\in\mathcal M'\cap\mathcal R^\omega$ with trace zero such that $\tau_\omega(\mathring{x}^*s\mathring{x}s)=0$.
Since $s$ commutes with both $x$ and $E_{\mathcal M}(x)$, we have $\mathring{x}s=s\mathring{x}$ and
\begin{equation*}
    \|\mathring{x}\|_2^2
    =\tau_\omega(\mathring{x}^*s\mathring{x}s)=0.
\end{equation*}
Thus, $x=E_{\mathcal M}(x)\in\mathcal M$.
It follows that
\begin{equation*}
    \mathcal M
    \subseteq(\mathcal M'\cap\mathcal M^\omega)'
    \cap\mathcal M^\omega
    \subseteq(\mathcal M'\cap\mathcal R^\omega)'
    \cap\mathcal M^\omega
    =\mathcal M.
\end{equation*}
This completes the proof.
\end{proof}

\section{Proof of \Cref{thm main-2}}
\label{sec proof-2}

In this section, we combine the trace estimates in \Cref{cor correlation} with an averaging argument to establish a commutator estimate for arbitrary type $\mathrm{II}_1$ factors.
The conclusion of \Cref{thm main-2} will then follow from countable saturation.

We begin with the following averaging lemma.

\begin{lemma}\label{lem averaging}
Let $\mathcal P$ be a type $\mathrm{II}_1$ factor, let $\mathcal Q\subseteq\mathcal P$ be a von Neumann subalgebra, and let $\mathcal F=\mathcal Q'\cap\mathcal P$.
Then for every $x\in\mathcal P$ and every unitary $u\in\mathcal P$, we have
\begin{equation*}
    \sup_{v,w\in\mathcal U(\mathcal Q)}
    \|[x,vuw]\|_2^2
    \geqslant 2\|x-E_{\mathcal F}(x)\|_2^2
    +\|[E_{\mathcal F}(x),u]\|_2^2.
\end{equation*}
\end{lemma}

\begin{proof}
Write $\mathcal U=\mathcal U(\mathcal Q)$ and $y=E_{\mathcal F}(x)$.
It follows from \cite[Lemma~1.2]{Popa-00} that
\begin{equation*}
    y\in\overline{\operatorname{co}}^{\|\cdot\|_2}
    \{vxv^*\colon v\in\mathcal U\}.
\end{equation*}
For every $v,w\in\mathcal U$, we have
\begin{align*}
    \|[x,vuw]\|_2^2
    &=\|v^*xv-u(wxw^*)u^*\|_2^2\\
    &=2\|x\|_2^2-2\operatorname{Re}
    \tau\bigl((v^*xv)^*u(wxw^*)u^*\bigr).
\end{align*}
Taking convex combinations independently in $v^*xv$ and $wxw^*$ and passing to the limit, we obtain
\begin{equation*}
	\sup_{v,w\in\mathcal U}\|[x,vuw]\|_2^2
    \geqslant 2\|x\|_2^2-2\operatorname{Re}\tau(y^*uyu^*)
    =2\|x-y\|_2^2+\|[y,u]\|_2^2,
\end{equation*}
where the last equality follows from the orthogonality of $x-y$ and $y$.
This completes the proof.
\end{proof}

Combining \Cref{cor correlation,lem averaging} with Kadison's normalcy theorem \cite{Kadison-62}, we obtain the following commutator estimate for arbitrary type $\mathrm{II}_1$ factors.

\begin{lemma}\label{lem commutator}
Let $\mathcal P$ be a type $\mathrm{II}_1$ factor.
Then for every integer $N\geqslant2$, there exists a homomorphism $\pi\colon\mathbb F_2\to\mathcal U(\mathcal P)$ such that
\begin{enumerate}
\item[$(1)$] $\tau(\pi(g))=0$ whenever $1\leqslant|g|\leqslant2N$;
\item[$(2)$] For every integer $2\leqslant k\leqslant N$ and every $x\in\mathcal P$, there exists a unitary $u\in\mathcal P$ such that
\begin{equation*}
    \|[u,\pi(a)]\|_2^2
    =\|[u,\pi(b)]\|_2^2=\frac{2}{k}
\end{equation*}
and
\begin{equation*}
    \|[u,x]\|_2^2
    \geqslant\|x\|_2^2-
    \sum_{|g|\leqslant k}
    |\tau(\pi(g)^*x)|^2.
\end{equation*}
\end{enumerate}
\end{lemma}

\begin{proof}
Applying \Cref{cor correlation} with $\Lambda=\{1-1/k\colon 2\leqslant k\leqslant N\}$, we obtain a homomorphism $\pi\colon\mathbb F_2\to S_d$.
Identify $M_d(\mathbb C)$ with a unital von Neumann subalgebra of $\mathcal P$.
Then (1) follows immediately from \Cref{cor correlation}~(1).

Let $\mathcal F=W^*(\pi(\mathbb F_2))$ and $\mathcal Q=\mathcal F'\cap\mathcal P$.
Since $\mathcal F$ is finite dimensional, it follows from \cite[Theorems~1 and~4]{Kadison-62} that $\mathcal Q'\cap\mathcal P=\mathcal F$.
Fix $2\leqslant k\leqslant N$ and let $\rho=1-1/k$.
By \Cref{cor correlation}~(2), there exists a symmetry $s\in M_d(\mathbb C)$ with trace zero such that
\begin{equation*}
    \|[s,\pi(a)]\|_2^2
    =\|[s,\pi(b)]\|_2^2
    =2(1-\rho)=\frac{2}{k}.
\end{equation*}
Moreover, for every $z\in\mathcal F$, we have
\begin{equation*}
	\|[s,z]\|_2^2
    =2\|z\|_2^2-2\tau(z^*szs)\geqslant2(1-\rho^k)
    \left(\|z\|_2^2-
    \sum_{|g|\leqslant k}
    |\tau(\pi(g)^*z)|^2\right).
\end{equation*}
Let $x\in\mathcal P$ and $y=E_{\mathcal F}(x)$.
Since $\tau(\pi(g)^*y)=\tau(\pi(g)^*x)$ for every $g\in\mathbb F_2$, it follows from \Cref{lem averaging} that
\begin{align*}
    \sup_{v,w\in\mathcal U(\mathcal Q)}
    \|[x,vsw]\|_2^2
    &\geqslant2\|x-y\|_2^2+\|[y,s]\|_2^2\\
    &\geqslant2(1-\rho^k)
    \left(\|x\|_2^2-
    \sum_{|g|\leqslant k}
    |\tau(\pi(g)^*x)|^2\right).
\end{align*}
Since $2(1-\rho^k)\geqslant2(1-e^{-1})>1$, there exist $v,w\in\mathcal U(\mathcal Q)$ such that
\begin{equation*}
    \|[x,vsw]\|_2^2
    \geqslant\|x\|_2^2-
    \sum_{|g|\leqslant k}|\tau(\pi(g)^*x)|^2.
\end{equation*}
Let $u=vsw$.
Since $v,w\in\mathcal F'$, we have
\begin{equation*}
    \|[u,\pi(r)]\|_2^2
    =\|v[s,\pi(r)]w\|_2^2
    =\frac{2}{k}
    \qquad(r=a,b).
\end{equation*}
This proves (2).
\end{proof}

We next use countable saturation to establish the following quantitative separation property.

\begin{lemma}\label{lem separation}
Let $\mathcal P$ be a countably saturated type $\mathrm{II}_1$ factor.
Then there exists a copy $\mathcal N\cong\mathcal L(\mathbb F_2)$ in $\mathcal P$ such that for every $x\in\mathcal P$, there exists a unitary $u\in\mathcal N'\cap\mathcal P$ satisfying
\begin{equation*}
    \|[u,x]\|_2^2
    \geqslant\|x-E_{\mathcal N}(x)\|_2^2.
\end{equation*}
\end{lemma}

\begin{proof}
For a pair of unitary operators $v_a,v_b\in\mathcal P$, let $v_g$ denote the corresponding word for every $g\in\mathbb F_2$.
For every integer $k\geqslant2$, let
\begin{equation*}
    F_k(x)=\|x\|_2^2-
    \sum_{|g|\leqslant k}|\tau(v_g^*x)|^2
    \qquad(x\in\mathcal P).
\end{equation*}
Consider the following countable family of conditions
on $v_a,v_b$:
\begin{equation*}
    \tau(v_g)=0
    \qquad(g\in\mathbb F_2\setminus\{1\})
\end{equation*}
and
\begin{equation*}
    \sup_{x\in(\mathcal P)_1}
    \inf_{u\in\mathcal U(\mathcal P)}
    \max\left\{
    \max_{r=a,b}\|[u,v_r]\|_2^2-\frac{2}{k},
    F_k(x)-\|[u,x]\|_2^2,0
    \right\}=0
    \qquad(k\geqslant2),
\end{equation*}
where $(\mathcal P)_1$ and $\mathcal U(\mathcal P)$ denote the closed unit ball and the unitary group of $\mathcal P$, respectively.
By \Cref{lem commutator}, every finite subfamily of these conditions is satisfiable.
By countable saturation, there exist unitary operators $v_a,v_b\in\mathcal P$ satisfying all these conditions.
Let $\mathcal N=W^*(v_a,v_b)$.
Since $\tau(v_g)=0$ for every $g\ne1$, we have $\mathcal N\cong\mathcal L(\mathbb F_2)$.

Fix $x\in(\mathcal P)_1$.
Since $\{v_g\colon g\in\mathbb F_2\}$ is an orthonormal basis of $L^2(\mathcal N)$, we have
\begin{equation*}
    F_k(x)\geqslant
    \|x\|_2^2-\|E_{\mathcal N}(x)\|_2^2
    =\|x-E_{\mathcal N}(x)\|_2^2
    \qquad(k\geqslant2).
\end{equation*}
It follows that the conditions
\begin{equation*}
    [u,v_a]=[u,v_b]=0,\qquad
    \|[u,x]\|_2^2
    \geqslant\|x-E_{\mathcal N}(x)\|_2^2
\end{equation*}
are approximately satisfiable by unitary operators $u\in\mathcal P$.
Applying countable saturation again, we obtain the desired unitary $u\in\mathcal N'\cap\mathcal P$.
The general case follows by rescaling.
\end{proof}

We now prove our second theorem.

\begin{proof}[Proof of \Cref{thm main-2}]
Let $\mathcal N$ be as in \Cref{lem separation}.
For every $x\in(\mathcal N'\cap\mathcal P)'\cap\mathcal P$,
there exists a unitary $u\in\mathcal N'\cap\mathcal P$
such that
\begin{equation*}
    \|x-E_{\mathcal N}(x)\|_2^2
    \leqslant\|[u,x]\|_2^2=0.
\end{equation*}
Thus, $x=E_{\mathcal N}(x)\in\mathcal N$.
This completes the proof.
\end{proof}

We next establish a commuting square property for separable subfactors satisfying the relative bicommutant identity.
We begin with the following consequence of Popa's local quantization principle.

\begin{lemma}\label{lem symmetry}
Let $\mathcal Q\subseteq\mathcal P$ be an inclusion of type $\mathrm{II}_1$ factors and let $\mathcal F=\mathcal Q'\cap\mathcal P$.
Then for every finite subset $X\subseteq\mathcal P\ominus\mathcal F$ and every $\varepsilon>0$, there exists a symmetry $s\in\mathcal Q$ with trace zero such that
\begin{equation*}
    |\tau(x^*sxs)|<\varepsilon
    \qquad(x\in X).
\end{equation*}
\end{lemma}

\begin{proof}
By Popa's local quantization principle (see the proof of \cite[Proposition~2.6]{HI-15}), there exists a finite partition of the identity $p_1,p_2,\ldots,p_m\in\mathcal Q$ such that
\begin{equation*}
    \sum_{j=1}^m\|p_jxp_j\|_2^2
    =\left\|\sum_{j=1}^mp_jxp_j\right\|_2^2
    <\frac{\varepsilon}{2}
    \qquad(x\in X).
\end{equation*}
Since each $p_j\mathcal Qp_j$ is diffuse, it contains a sequence of symmetries with trace zero converging weakly to zero.
Thus, we may choose successively symmetries $s_j\in p_j\mathcal Qp_j$ with trace zero such that
\begin{equation*}
    |\tau(x^*s_ixs_j)|<\frac{\varepsilon}{2m^2}
    \qquad(x\in X,\ i\ne j).
\end{equation*}
Let $s=\sum_{j=1}^ms_j$.
Clearly, $s$ is a symmetry in $\mathcal Q$ with trace zero.
For every $x\in X$, the Cauchy--Schwarz inequality gives
\begin{align*}
    |\tau(x^*sxs)|
    &\leqslant\sum_{j=1}^m|\tau(x^*s_jxs_j)|
    +\sum_{i\ne j}|\tau(x^*s_ixs_j)|\\
    &\leqslant\sum_{j=1}^m\|p_jxp_j\|_2^2
    +\frac{\varepsilon}{2}
    <\varepsilon.
\end{align*}
This completes the proof.
\end{proof}

Combining \Cref{lem symmetry} with countable saturation, we obtain the following commuting square property (see \cite[Section~1.2]{Popa-14} for the terminology).

\begin{proposition}\label{prop commuting-square-saturated}
Let $\mathcal P$ be a countably saturated type $\mathrm{II}_1$ factor and let $\mathcal N\subseteq\mathcal P$ be a separable subfactor satisfying $(\mathcal N'\cap\mathcal P)'\cap\mathcal P=\mathcal N$.
Then for every separable von Neumann subalgebra $\mathcal N\subseteq\mathcal A\subseteq\mathcal P$, there exists a symmetry $s\in\mathcal N'\cap\mathcal P$ with trace zero such that
\begin{equation*}
    E_{\mathcal A}(sxs)=E_{\mathcal N}(x)
    \qquad(x\in\mathcal A).
\end{equation*}
In particular, the following diagram is a commuting square:
\begin{equation*}
    \begin{matrix}
        \mathcal A & \subseteq & \mathcal P\\
        \cup & & \cup\\
        \mathcal N & \subseteq & s\mathcal As.
    \end{matrix}
\end{equation*}
\end{proposition}

\begin{proof}
Let $\mathcal Q=\mathcal N'\cap\mathcal P$.
Since $\mathcal Q'\cap\mathcal P=\mathcal N$, we have $\mathcal Z(\mathcal Q)=\mathcal Q\cap\mathcal N=\mathbb C1$.
Moreover, $\mathcal Q$ is infinite dimensional, since otherwise $\mathcal P\cong\mathcal Q\otimes \mathcal N$ would be separable.
Thus, $\mathcal Q$ is a type $\mathrm{II}_1$ factor.
Write $\mathring{x}=x-E_{\mathcal N}(x)$ for $x\in\mathcal P$.
Then for every symmetry $s\in\mathcal Q$, we have
\begin{equation*}
    \tau(x^*sxs)=\|E_{\mathcal N}(x)\|_2^2
    +\tau(\mathring{x}^*s\mathring{x}s).
\end{equation*}
By \Cref{lem symmetry}, the separability of $\mathcal A$ and countable saturation, there exists a symmetry $s\in\mathcal Q$ with trace zero such that
\begin{equation*}
    \tau(x^*sxs)=\|E_{\mathcal N}(x)\|_2^2
    \qquad(x\in\mathcal A).
\end{equation*}
By polarization, we obtain
\begin{equation*}
    \tau(y^*sxs)=\tau(y^*E_{\mathcal N}(x))
    \qquad(x,y\in\mathcal A).
\end{equation*}
Thus, $E_{\mathcal A}(sxs)=E_{\mathcal N}(x)$ for every $x\in\mathcal A$.
It follows that
\begin{equation*}
    E_{\mathcal A}E_{s\mathcal As}
    =E_{s\mathcal As}E_{\mathcal A}
    =E_{\mathcal N}.
\end{equation*}
This completes the proof.
\end{proof}

The commuting square property in \Cref{prop commuting-square-saturated} yields the following exact commutator identity.

\begin{corollary}\label{cor separation-saturated}
Let $\mathcal P$ and $\mathcal N$ be as in \Cref{prop commuting-square-saturated}.
Then for every $\|\cdot\|_2$-separable subset $X\subseteq\mathcal P$, there exists a symmetry $s\in\mathcal N'\cap\mathcal P$ with trace zero such that
\begin{equation*}
    \|[x,s]\|_2^2=2\|x-E_{\mathcal N}(x)\|_2^2
    \qquad(x\in X).
\end{equation*}
\end{corollary}

\begin{proof}
Let $\mathcal A=W^*(\mathcal N,X)$.
By \Cref{prop commuting-square-saturated}, there exists a symmetry $s\in\mathcal N'\cap\mathcal P$ with trace zero such that $E_{\mathcal A}(sxs)=E_{\mathcal N}(x)$ for every $x\in X$.
It follows that
\begin{align*}
    \|[x,s]\|_2^2
    &=2\|x\|_2^2-2\operatorname{Re}\tau(x^*sxs)\\
    &=2\|x\|_2^2-2\|E_{\mathcal N}(x)\|_2^2
    =2\|x-E_{\mathcal N}(x)\|_2^2
\end{align*}
for every $x\in X$.
This completes the proof.
\end{proof}

\section*{Acknowledgments}
Shortly after the first version of this paper, written by the first author, appeared on the arXiv, Ando and Goldbring \cite{AG-26} posted another solution to the ultrapower bicommutant problem by constructing a nonamenable group factor which is normal in its own ultrapower.


\begin{thebibliography}{99}


\bibitem{AG-26}
H.~Ando, I.~Goldbring.
\emph{A counterexample to the ultrapower bicommutant conjecture.}
Preprint, arXiv:2612.18868 (2026).


\bibitem{AGS-12}
G.~Arzhantseva, E.~Guentner, J.~\v Spakula.
\emph{Coarse non-amenability and coarse embeddings.}
Geom. Funct. Anal. 22 (2012), no. 1, 22--36.
MR2899681


\bibitem{Connes-73}
A.~Connes.
\emph{Une classification des facteurs de type $\mathrm{III}$.}
(French)
Ann. Sci. \'Ecole Norm. Sup. (4) 6 (1973), 133--252.
MR0341115


\bibitem{Connes-76}
A.~Connes.
\emph{Classification of injective factors. Cases $\mathrm{II}_1$, $\mathrm{II}_\infty$, $\mathrm{III}_\lambda$, $\lambda\neq1$.}
Ann. of Math. (2) 104 (1976), no. 1, 73--115.
MR0454659


\bibitem{FHS-14}
I.~Farah, B.~Hart, D.~Sherman.
\emph{Model theory of operator algebras II: model theory.}
Israel J. Math. 201 (2014), no. 1, 477--505.
MR3265292


\bibitem{FK-51}
B.~Fuglede, R.~Kadison.
\emph{On a conjecture of Murray and von Neumann.}
Proc. Nat. Acad. Sci. U.S.A. 37 (1951), 420--425.
MR0043390


\bibitem{HI-15}
C.~Houdayer, Y.~Isono.
\emph{Free independence in ultraproduct von Neumann algebras and applications.}
J. Lond. Math. Soc. (2) 92 (2015), no. 1, 163--177.
MR3384510


\bibitem{Kadison-62}
R.~Kadison.
\emph{Normalcy in operator algebras.}
Duke Math. J. 29 (1962), 459--464.
MR0149324


\bibitem{KR-97}
R.~Kadison, J.~Ringrose.
\emph{Fundamentals of the theory of operator algebras. Vol.~II. Advanced theory.}
Corrected reprint of the 1986 original.
Grad. Stud. Math., 16.
American Mathematical Society, Providence, RI, 1997. pp. i--xxii and 399--1074.
MR1468230


\bibitem{KE-26}
S.~Kunnawalkam Elayavalli.
\emph{50 Open Problems: Ultraproduct $\mathrm{II}_1$ factors.}
Preprint, arXiv:2511.20377v3 (2026).


\bibitem{MvN-36}
F.~Murray, J.~von Neumann.
\emph{On rings of operators.}
Ann. of Math. (2) 37 (1936), no. 1, 116--229.
MR1503275


\bibitem{Popa-00}
S.~Popa.
\emph{On the relative Dixmier property for inclusions of $C^*$-algebras.}
J. Funct. Anal. 171 (2000), no. 1, 139--154.
MR1742862


\bibitem{Popa-14}
S.~Popa.
\emph{Independence properties in subalgebras of ultraproduct $\mathrm{II}_1$ factors.}
J. Funct. Anal. 266 (2014), no.~9, 5818--5846.
MR3182961


\bibitem{Popa-21}
S.~Popa.
\emph{$W^*$-News.}
Q3: Bicommutant characterization of the hyperfinite $\mathrm{II}_1$ factor.
June 16, 2021.
\url{https://sorintpopa.wordpress.com/2021/06/16/q3-bicommutant-characterization-of-the-hyperfinte-ii1-factor/}.



\end{thebibliography}
\end{document}